\documentclass[final,3p,times]{elsarticle}
\usepackage{amssymb}
\usepackage{a4wide,enumerate,xcolor}
\usepackage{amsmath,comment}
\usepackage{amsthm}

\allowdisplaybreaks

\newcommand{\R}{{\mathbb R}}

\newtheorem{theorem}{Theorem}
\newtheorem{lemma}[theorem]{Lemma}

\begin{document}
    \title{A Triangle Condition for the Shigesada-Kawasaki-Teramoto Cross-Diffusion System\tnoteref{t1}}

    \author[a]{Bang Du}
    \ead{dubang5@mail.sysu.edu.cn}

    \author[a]{Peihao Huang\corref{cor}}
    \ead{huangph25@mail2.sysu.edu.cn}
    \address[a]{School of Mathematics (Zhuhai), Sun Yat-sen University, Zhuhai 519082, Guangdong Province, China}
    
    \cortext[cor]{Corresponding author.}
%%        \affiliation[1]{
%%                organization={School of Mathematics},
%%                addressline={Sun Yat-Sen University},
%%                city={Zhuhai},
%%                postcode={519082},
%%                state={Guangdong Province},
%%                country={China}
%%            }

    \date{\today}
    \tnotetext[t1]{The authors acknowledge support from the National Natural Science Foundation of China (NSFC),  grant 12601396.}
    
    \begin{abstract}
        For three species Shigesada-Kawasaki-Teramoto cross-diffusion system, we prove that the positive definiteness of mobility (or Onsager) matrix is equivalent to triangle condition. This condition encompasses detailed balance condition and weak cross-diffusion condition, both of which are sufficient but not necessary for the positive definiteness of the mobility matrix. Furthermore, the existence of global-in-time weak solution to this cross-diffusion system is proved under triangle condition.
    \end{abstract}
    
    
    \maketitle
    
    %%%%%%%%%%%%%%%%%%%%%%%%%%%%%%%%%%%%%%%%%%%%%%%%%%%%%%%%%%%%%%%%%%%

    \section{Introductuon}
    The Shigesada-Kawasaki-Teramoto (SKT) system was introduced in \cite{SKT1979} to describe the spatial segregation of two competing population species whose diffusion rates depend on the densities of both species. The system was extended to an arbitrary number of species in \cite{ZJ2017}. The existence of global weak solutions for an multispecies system was established in \cite{CDJ2018} under either the detailed balance condition or the weak cross-diffusion condition, both guaranteeing the positive definiteness of the mobility matrix required for the existence result. In this paper, we introduce a new condition which covers the previous conditions assumed in \cite{CDJ2018}. In fact, the detailed balance condition and the weak cross-diffusion condition in \cite{CDJ2018} are sufficient conditions for the positive definiteness of the mobility matrix, whereas the triangle condition proposed in this paper is necessary and sufficient.
    
    We consider the three species cross-diffusion equations for the population densities $u_i$
    \begin{align} \label{1.u}
        \partial_t u_i - {\rm div} \left(\sum_{j=1}^3 A_{ij}(u)\nabla u_j\right) =0 \,\, \text{in }\Omega , \, t>0, \quad A_{ij}(u)=\delta_{ij}\left(a_{i0}+\sum_{k=1}^3 a_{ik}u_k\right)+ a_{ij}u_i,
    \end{align}
    where $\Omega \subset \mathbb{R}^d$ ($d\ge 1$) is a bounded domain with Lipschitz boundary, subject to no-flux boundary conditions and initial conditions
    \begin{align*}
        \sum_{j=1}^3 A_{ij}(u)\nabla u_j \cdot \nu =0 \,\, \text{on } \partial \Omega,\, t>0, \quad
        u_i(\cdot,\, 0) = u_i^0 \,\, \text{in } \Omega, \quad i=1,2,3,
    \end{align*}
    where diffusion coefficients $a_{i0},\,a_{ij} >0,\, i,j=1,2,3$. The entropy density $h$ and its Hessian matrix is given by
    \begin{align*}
        h(u)  = \sum_{i=1}^3 \pi_i \left( u_i(\log u_i-1)+1\right), \quad H(u)= \left(\delta_{ij} \pi_i u_i^{-1}\right)_{1\le i,j \le 3}, \quad \text{where $\pi=(\pi_1,\pi_2,\pi_3)$ to be determined.}
    \end{align*}
    The goal of this paper is to establish a criterion for the positive definiteness of $H(u)A(u)$ and prove the global existence of weak solutions under this criterion. We introduce
    \begin{align*}
        r_{ij} = \frac{1}{2} \log \frac{a_{ij}}{a_{ji}},\quad \beta_{ij} = 2\sinh^{-1}\left( \frac{a_{ii}a_{jj}}{a_{ij}a_{ji}} \right)^{1/4}.
    \end{align*}
    $r_{ij}$ measures the asymmetry between $a_{ij}$ and $a_{ji}$. In graph theory, $r_{ij}$ describes the directional asymmetry of an edge in a directed graph, whereas $\beta_{ij}$ represents the maximum capacity for this asymmetry. We impose the triangle condition on the diffusion coefficients $a_{ij}$
    \begin{align}\label{1.tc}
        |r_{12}+r_{23}+r_{31}| \le \beta_{12}+\beta_{23}+\beta_{31} \text{, or equivalently } \left| \log \left(\frac{a_{12}a_{23}a_{31}}{a_{21}a_{32}a_{13}}\right) \right| \le 4 \sum_{i<j} \sinh^{-1}\left( \frac{a_{ii}a_{jj}}{a_{ij}a_{ji}} \right)^{1/4}.
    \end{align}
    If the inequality holds strictly, we call it strict triangle condition. The triangle condition says that for a directed triangle, the absolute value of the sum of the asymmetries along the edges is bounded by the total capacity of the edges.
    
    In the following, we set $Q_T=(0,T) \times \Omega$. Our main results are as follows.
    \begin{theorem}\label{thm.equiv}
        Let $a_{i0}, \, a_{ij}>0$ for $1\le i,j\le 3$. Then the following statements are equivalent
        \begin{itemize}
            \item[(i)] (positive definiteness) There exits $\pi >0$ such that for any $z\in \mathbb{R}^3 \setminus \{0\}$ and $u \in \mathbb{R}^3_+$
            \begin{align} \label{1.pd}
                z^{\top}H(u)A(u)z>0.
            \end{align}
            \item[(ii)] (entropy estimate) There exits $\pi >0$ such that for any $z\in \mathbb{R}^3$ and $u \in \mathbb{R}^3_+$
            \begin{align}\label{1.ee}
                z^{\top}H(u)A(u)z\ge \sum_{i=1}^3 \pi_i a_{i0} u_i^{-1} z_i^2.
            \end{align}
            \item[(iii)] The triangle condition \eqref{1.tc} holds.
        \end{itemize}
        Furthermore, if the strict triangle condition holds, one has $z^{\top} H(u)A(u) z \ge \kappa \sum_{i=1}^3 z_i^2$, where $\kappa>0$ is a constant.
    \end{theorem}
    Detailed balance condition means that there exists $\pi_i>0$ such that $\pi_i a_{ij} = \pi_j a_{ji}$ for all $i \neq j$ while the weak cross-diffusion condition means $\min_{i=1,2,3} \left\{ \pi_i a_{ii} - \frac{1}{4} \sum_{j=1}^3 (\sqrt{\pi_i a_{ij}} - \sqrt{\pi_j a_{ji}})^2 \right\} \ge 0$ (see \cite{CDJ2018} for details). If these two conditions are satisfied, then the triangle condition holds. In fact, Lemmas 4 and 6 in \cite{CDJ2018} show that these two conditions imply $z^{\top}H(u)A(u)z \ge \sum_{i=1}^3 \pi_i a_{i0} u_i^{-1} z_i^2$, thus the triangle condition \eqref{1.tc} follows from Theorem \ref{thm.equiv}.

    \begin{theorem}\label{thm.ex}
        Let $T>0$, $a_{i0}, \, a_{ij}>0$ for $1\le i,j\le 3$ and $u^0=(u_1^0, u_2^0, u_3^0)$ be such that $u_i^0\ge 0$ for $i=1,2,3$ and $\int_{\Omega} h(u^0) \, {\rm d}x < \infty$. Let strict triangle condition holds. Then there exists a weak solution $u=(u_1,u_2,u_3)$ to \eqref{1.u} satisfying $u_i \ge 0$ in $\Omega$, $t>0$, and
        \begin{align*}
            u_i \in L^2(0,T;\,H^1(\Omega)), \quad 
            u_i \in L^{\infty}(0,T;\,L^1(\Omega)) \cap L^{2+2/d}(Q_T), \quad \partial_t u_i \in L^{q'}(0,T;\,W^{1,q}(\Omega)'),
        \end{align*}
        where $q=2(d+1)$. The solution $u$ solves \eqref{1.u} in the weak sense
        \begin{align*}
            \int_0^T \langle \partial_t u, \phi \rangle \, {\rm d}t + \int_0^T \int_{\Omega} \nabla \phi \colon A(u) \nabla u \, {\rm d}x {\rm d}t = 0,\quad \text{for all $\phi \in L^{q}(0,T;\, W^{1,q}(\Omega))$}.
        \end{align*}
    \end{theorem}

    \section{Proof of Theorem 1}
    The implication from (ii) to (iii) follows from Lemma \ref{lem.nec}, whose proof relies on Lemmas \ref{lem.eq} and \ref{lem.bd}. Conversely, the implication from (iii) to (ii) follows from Lemma \ref{lem.suf}, whose proof relies on Lemmas \ref{lem.nor} and \ref{lem.cons}. The equivalence of (i) and (ii) is established in page \pageref{proof.1} when proving Theorem 1.
    \begin{lemma}\label{lem.eq}
        For any $\pi>0$, $z\in \mathbb{R}^3$ and $u \in \mathbb{R}^3_+$, then
        \begin{align}\label{2.eq1}
            z^{\top}H(u)A(u)z = \sum_{i=1}^3 \pi_i a_{i0} u_i^{-1} z_i^2 + \sum_{i<j}\left(\sqrt{\pi_i a_{ij}  u_j u_i^{-1}} z_i + \sqrt{\pi_j a_{ji} u_i u_j^{-1}}z_j \right)^2 + 2z^{\top}Sz,
        \end{align}
        where
        \begin{align*}
            S_{ii}=\pi_i a_{ii}, \quad S_{ij} = \frac{1}{4}(\sqrt{\pi_i a_{ij}} - \sqrt{\pi_j a_{ji}})^2, \,\, \text{for all } i\neq j.
        \end{align*}
    \end{lemma}
    \begin{proof}
        Recalling $A_{ij}(u)=\delta_{ij}\left(a_{i0}+\sum_{k=1}^3 a_{ik}u_k\right)+ a_{ij}u_i$ , a computation shows
        \begin{align}\label{eqt.HA}
            z^{\top}H(u)A(u)z=& \sum_{i=1}^3 \pi_i a_{i0} u_i^{-1} z_i^2+2\sum_{i=1}^3 \pi_i a_{ii} z_i^2+ \sum_{i,j=1,i\ne j}^3 \pi_i a_{ij} u_j u_i^{-1} z_i^2+ \sum_{i,j=1,i\ne j}^3 \pi_i a_{ij} z_i z_j\nonumber\\
            =:&I_1+I_2+I_3+I_4.
        \end{align}
        Using the equality $a+b = (\sqrt{a} - \sqrt{b})^2 + 2 \sqrt{ab}$ for $a,\,b\ge 0$, we have
        \begin{align*}
            I_4 &=  \sum_{i<j} (\pi_i a_{ij}+\pi_j a_{ji})z_i z_j= \sum_{i<j} (\sqrt{\pi_i a_{ij}} - \sqrt{\pi_j a_{ji}})^2 z_i z_j + 2 \sum_{i<j} \sqrt{\pi_i a_{ij}\pi_j a_{ji}} z_i z_j \\
            &= \frac{1}{2} \sum_{i\neq j} (\sqrt{\pi_i a_{ij}} - \sqrt{\pi_j a_{ji}})^2 z_i z_j + 2 \sum_{i<j} \sqrt{\pi_i a_{ij}\pi_j a_{ji}} z_i z_j =:I_{41}+I_{42}.
        \end{align*}
        Then
        \begin{align*}
            I_3+I_{42} &= \sum_{i<j} (\pi_i a_{ij}  u_j u_i^{-1} z_i^2 + \pi_j a_{ji} u_i u_j^{-1} z_j^2) + 2 \sum_{i<j} \sqrt{\pi_i a_{ij}\pi_j a_{ji}} z_i z_j \\
            &= \sum_{i<j}\left(\sqrt{\pi_i a_{ij}  u_j u_i^{-1}} z_i + \sqrt{\pi_j a_{ji} u_i u_j^{-1}}z_j \right)^2.
        \end{align*}
        Hence
        \begin{align*}
            z^{\top}H(u)A(u)z = \sum_{i=1}^3 \pi_i a_{i0} u_i^{-1} z_i^2 + \sum_{i<j}\left(\sqrt{\pi_i a_{ij}  u_j u_i^{-1}} z_i + \sqrt{\pi_j a_{ji} u_i u_j^{-1}}z_j \right)^2 + 2z^{\top}Sz.
        \end{align*}
    \end{proof}
    Lemma \ref{lem.eq} provides an explicit expression for the quadratic form associated with $HA$, while Lemma \ref{lem.bd} below establishes an important inequality required by Lemma \ref{lem.nec}.
    \begin{lemma}\label{lem.bd}
        If there exits $\pi >0$ such that \eqref{1.ee} holds for any $z\in \mathbb{R}^3$ and $u \in \mathbb{R}^3_+$, then 
        \begin{align*}
            (\sqrt{\pi_i a_{ij}}-\sqrt{\pi_j a_{ji}})^2 \le 4\sqrt{\pi_i a_{ii} \pi_j a_{jj}}, \quad \text{for all } i\neq j.
        \end{align*}
    \end{lemma}
    \begin{proof}
        For any $z\in \R^3$ and $u \in \R^3_+$, it follows from \eqref{1.ee} and \eqref{eqt.HA} that
        \begin{align}\label{2.inq1}
            2\sum_{i=1}^3 \pi_i a_{ii} z_i^2 + \sum_{i,j=1,i\ne j}^3 \pi_i a_{ij} u_j u_i^{-1} z_i^2+ \sum_{i,j=1,i\ne j}^3 \pi_i a_{ij} z_i z_j \ge 0.
        \end{align}
        For distinct $i,j,k \in \{1,2,3\}$, for $\varepsilon>0$, we can take
        \begin{align*}
            z_i=\sqrt{\pi_j a_{jj}}, \quad z_j=-\sqrt{\pi_i a_{ii}}, \quad z_k=0,\quad u_i = 1,\quad u_j = \sqrt{\frac{a_{ii}a_{ji}}{a_{jj}a_{ij}}}, \quad u_k=\varepsilon.
        \end{align*}
        We compute \eqref{2.inq1} term by term
        \begin{align*}
            &2\sum_{i=1}^3 \pi_i a_{ii} z_i^2 = 2\pi_i a_{ii} \pi_j a_{jj} + 2\pi_j a_{jj} \pi_i a_{ii} = 4\pi_i a_{ii} \pi_j a_{jj},\sum_{i,j=1,i\ne j}^3 \pi_i a_{ij} z_i z_j = -(\pi_i a_{ij}+\pi_j a_{ji}) \sqrt{\pi_i a_{ii}\pi_j a_{jj}},\qquad\\\
            &\sum_{i,j=1,i\ne j}^3 \pi_i a_{ij} u_j u_i^{-1} z_i^2 =2\sqrt{\pi_i a_{ij}\pi_j a_{ji}} \sqrt{\pi_i a_{ii}\pi_j a_{jj}} +\varepsilon \left(\pi_i a_{ik} \pi_j a_{jj}+\pi_j a_{jk} \sqrt{\frac{a_{jj}a_{ij}}{a_{ii}a_{ji}}} \pi_i a_{ii}\right).
        \end{align*}
        Therefore, taking the limit $\varepsilon \to 0$, we obtain
        \begin{align*}
            4\pi_i a_{ii} \pi_j a_{jj} \ge (\sqrt{\pi_i a_{ij}}-\sqrt{\pi_j a_{ji}})^2 \sqrt{\pi_i a_{ii}\pi_j a_{jj}}.
        \end{align*}
        This finishes the proof.
    \end{proof}
    We next prove Lemma \ref{lem.nec}, which establishes the implication from (ii) to (iii). We introduce 
        \begin{align}\label{eqt.eta}
            &\mu_i = \frac{1}{2}\log \pi_i, \quad\eta_{ij} = \mu_i-\mu_j+r_{ij} = \frac{1}{2} \log \frac{\pi_i a_{ij}}{\pi_j a_{ji}}.
        \end{align}
    \begin{lemma}\label{lem.nec}
        If there exits $\pi >0$ such that \eqref{1.ee} holds for any $z\in \mathbb{R}^3$ and $u \in \mathbb{R}^3_+$. Then \eqref{1.tc} holds.
    \end{lemma}
    \begin{proof}
        A simple computation shows that
        \begin{align*}
            (\sqrt{\pi_i a_{ij}}-\sqrt{\pi_j a_{ji}})^2 &= \sqrt{\pi_i a_{ij} \pi_j a_{ji}} (\exp(\eta_{ij})+\exp(\eta_{ji})-2)=2\sqrt{\pi_i a_{ij} \pi_j a_{ji}} (\cosh(\eta_{ij})-1)\\
            &=4\sqrt{\pi_i a_{ij} \pi_j a_{ji}} \sinh^2 \left(\frac{\eta_{ij}}{2}\right).
        \end{align*}
        By Lemma \ref{lem.bd}, we obtain $ \sinh^2 (\eta_{ij}/2 ) \le \sqrt{(a_{ii}a_{jj})/(a_{ij}a_{ji})} $.
        In view of $\sinh^2 (s/2)$ is even and $\sinh(s/2)$ is nonnegative on $[0,\,\infty)$, we have $ \sinh( |\eta_{ij}|/2 )  \le \sqrt[4]{(a_{ii}a_{jj})/(a_{ij}a_{ji})} $.
        Since $\sinh(s/2)$ is strictly increasing on $[0,\,\infty)$ and has an inverse, then
        \begin{align*}
            |\eta_{ij}| \le 2\sinh^{-1}\left( \frac{a_{ii}a_{jj}}{a_{ij}a_{ji}} \right)^{1/4}=\beta_{ij}, \quad \text{for all } i\neq j.
        \end{align*}
        Notice that around the triangle the $\mu$'s cancel, then
        \begin{align*}
            |r_{12}+r_{23}+r_{31}| &= |(\mu_1-\mu_2+r_{12}) + (\mu_2-\mu_3+r_{23}) + (\mu_3-\mu_1+r_{31})|\\
            &=|\eta_{12}+\eta_{23}+\eta_{31}| \le |\eta_{12}| + |\eta_{23}| + |\eta_{31}| \le \beta_{12}+\beta_{23}+\beta_{31}.
        \end{align*}
        This shows that triangle condition holds.
    \end{proof}
    Proving (iii) $\Rightarrow$ (ii) relies on the positive semidefiniteness of $S$, reduced to that of $M$ defined below.
    \begin{lemma}\label{lem.nor}
        Assume that $\mu_i,\eta_i,r_i$ satisfied $\eqref{eqt.eta}$. Let $D = \text{diag}\{ \sqrt{\pi_1 a_{11}},\, \sqrt{\pi_2 a_{22}},\, \sqrt{\pi_3 a_{33}} \}$ and define $M:= D^{-1} SD^{-1}$, one has
        \begin{align*}
            M_{ii}=1,\quad M_{ij} = \left(\frac{a_{ij}a_{ji}}{a_{ii}a_{jj}}\right)^{1/2} \sinh^2 \left(\frac{\eta_{ij}}{2}\right), \,\, \text{for all } i\neq j.
        \end{align*}
        In particular, $S$ is positive semi-definite if and only if $M$ is positive semi-definite.
    \end{lemma}
    \begin{proof}
        The proof follows from a direct computation as in the first three lines of the proof of Lemma \ref{lem.nec}.
    \end{proof}
    
    \begin{lemma}\label{lem.cons}
        Let $c = r_{12}+r_{23}+r_{31}$ and triangle condition \eqref{1.tc} holds. Then there exits a unique $s_0 \in [0,\,1]$ such that
        \begin{align}\label{2.s_0}
            2 \sum_{i<j} \sinh^{-1} \left( \left( \frac{a_{ii}a_{jj}}{a_{ij}a_{ji}} \right)^{1/4} \sqrt{s_0} \right) = |c|.
        \end{align}
        Moreover, using this parameter, one can choose $\pi>0$ such that
        \begin{align}\label{eqt.Ms0}
            M=(1-s_0)I+s_0\textbf{1} \textbf{1}^{\top}, \quad S=DMD \text{ is positive semi-definite},
        \end{align}
        where $\textbf{1} = (1,1,1)^{\top}$.
    \end{lemma}
    \begin{proof}
        We aim to prove \eqref{eqt.Ms0} by choosing a specific $\eta_{ij}$. We introduce the auxiliary function, for all $i\neq j$
        \begin{align*}
            \eta_{ij}(s) = 2\sinh^{-1} \left( \left( \frac{a_{ii}a_{jj}}{a_{ij}a_{ji}} \right)^{1/4} \sqrt{s} \right), \quad s \in [0,\,1].
        \end{align*}
        Notice that
        \begin{align*}
            \sinh^2 \left(\frac{\eta_{ij}(s)}{2}\right) = \left(\frac{a_{ii}a_{jj}}{a_{ij}a_{ji}} \right)^{1/2} s, \quad \eta_{ij}(0)=0,\quad \eta_{ij}(1)=2\sinh^{-1} \left(\frac{a_{ii}a_{jj}}{a_{ij}a_{ji}} \right)^{1/4}=\beta_{ij}.
        \end{align*}
        Moreover, $\eta_{ij}$ is continuous and strictly increasing on $[0,\,1]$. Then $0 \le \eta_{ij}(s) \le \beta_{ij}$ for all $s \in [0,\,1]$. Consider the total auxiliary function $\Psi(s) = \eta_{12}(s)+\eta_{23}(s)+\eta_{31}(s)$, obviously, $\Psi$ is continuous and strictly increasing on $[0,\,1]$ with
        \begin{align*}
            \Psi(0) = 0,\quad \Psi(1) =\beta_{12}+\beta_{23}+\beta_{31}.
        \end{align*}
        By the triangle condition \eqref{1.tc} and intermediate value theorem, there exists a unique $s_0 \in [0,\,1]$ such that $\Psi(s_0) = |c|$, which shows \eqref{2.s_0}. Let
        \begin{align*}
            \eta_{12} =\operatorname{sgn}(c) \eta_{12}(s_0), \quad \eta_{23} =\operatorname{sgn}(c) \eta_{23}(s_0), \quad \eta_{31} =\operatorname{sgn}(c) \eta_{31}(s_0),
        \end{align*}
        then $\eta_{ij}$ have the following properties
        \begin{align*}
            &\eta_{12}+\eta_{23}+\eta_{31} = \operatorname{sgn}(c) (\eta_{12}(s_0)+\eta_{23}(s_0)+\eta_{31}(s_0)) = \operatorname{sgn}(c) \Psi(s_0)=\operatorname{sgn}(c) |c| = c,\\
            &|\eta_{12}| \le \eta_{12}(s_0) \le \beta_{12}, \quad |\eta_{23}| \le \eta_{23}(s_0) \le \beta_{23},\quad |\eta_{31}| \le \eta_{31}(s_0) \beta_{31},\\ &\sinh^2\left(\frac{\eta_{ij}}{2}\right) = \sinh^2\left(\frac{\operatorname{sgn}(c)\eta_{ij}(s_0)}{2}\right) = \sinh^2\left(\frac{\eta_{ij}(s_0)}{2}\right) = \left(\frac{a_{ii}a_{jj}}{a_{ij}a_{ji}} \right)^{1/2}s_0.
        \end{align*}
        In order to apply Lemma \ref{lem.nor}, we next choose suitable  $\mu_i$ and  $\pi_i$ such that \eqref{eqt.eta} holds. In fact, we can choose $\mu_1 = r_{31}-\eta_{31}, \mu_2 = \eta_{23}-r_{23}, \mu_3=0$ and $\pi_i = \exp (2\mu_i)$. Then  \eqref{eqt.eta} follows from $r_{12}+r_{23}+r_{31}=c=\eta_{12}+\eta_{23}+\eta_{31}$. In view of Lemma \ref{lem.nor}, one has
        \begin{align*}
            M_{ii} = 1,\quad M_{ij} = \left(\frac{a_{ij}a_{ji}}{a_{ii}a_{jj}}\right)^{1/2}\sinh^2\left(\frac{\eta_{ij}}{2}\right)=s_0, \,\, \text{for all } i\neq j,
        \end{align*}
        thus $M=(1-s_0)I+s_0\textbf{1} \textbf{1}^{\top}$.
        For any $z \in \mathbb{R}^3$
        \begin{align*}
            z^{\top} M z = (1-s_0)\sum_{i=1}^3 z_i^2 + s_0 \left(\sum_{i=1}^3 z_i\right)^2 \ge 0.
        \end{align*}
        Then $M$ is positive semi-definite. By Lemma \ref{lem.nor}, $S=DMD$ is positive semi-definite. 
        
    \end{proof}
    We next prove Lemma \ref{lem.suf}, which establishes the implication from (iii) to (ii).
    \begin{lemma}\label{lem.suf}
        Let triangle condition \eqref{1.tc} holds, choose $s_0$ and $\pi$ in Lemma \ref{lem.cons}. Then for any $z\in \mathbb{R}^3$ and $u \in \mathbb{R}^3_+$
        \begin{align}\label{2.eq2}
            z^{\top} H(u)A(u) z =& \sum_{i=1}^3 \pi_i a_{i0} u_i^{-1} z_i^2 + \sum_{i<j}\left(\sqrt{\pi_i a_{ij}  u_j u_i^{-1}} z_i + \sqrt{\pi_j a_{ji} u_i u_j^{-1}}z_j \right)^2\\
            &+2(1-s_0) \sum_{i=1}^3 \pi_i a_{ii} z_i^2 + 2s_0 \left(\sum_{i=1}^3 \sqrt{\pi_i a_{ii}} z_i \right)^2.\nonumber
        \end{align}
        Moreover, if strict triangle condition holds, then 
        \begin{align}\label{2.inq2}
            z^{\top} H(u)A(u) z \ge  \kappa \sum_{i=1}^3 z_i^2, \quad \text{where } \kappa = 2(1-s_0)\min\limits_{i=1,2,3} \{\pi_i a_{ii}\}>0.
        \end{align}
    \end{lemma}
    \begin{proof}\label{proof.1}
        By Lemma \ref{lem.nor} and Lemma \ref{lem.cons}, for any $z \in \mathbb{R}^3$
        \begin{align}\label{2.S}
            z^{\top} Sz = (Dz)^{\top} M (Dz)= (1-s_0)\sum_{i=1}^3 \pi_i a_{ii}z_i^2 + s_0 \left(\sum_{i=1}^3 \sqrt{\pi_i a_{ii}}z_i\right)^2.
        \end{align}
        Then \eqref{2.eq2} follows immediately from \eqref{2.eq1} and \eqref{2.S}. If strict triangle condition holds, that is $|c| < \beta_{12}+\beta_{23}+\beta_{31}$. Since $\Psi$ is strictly increasing and $\Psi(1)=\beta_{12}+\beta_{23}+\beta_{31}$ and $\Psi(s_0)=|c|$, this implies $s_0<1$. Therefore, dropping the nonnegative terms in \eqref{2.eq2}, we obtain \eqref{2.inq2}.
    \end{proof}
    
    \begin{proof}[proof of Theorem 1]
        (i) $\Rightarrow$ (ii): If \eqref{1.ee} is not satisfied, there exists $\tilde{z} \in \mathbb{R}^3$ and $\tilde{u} \in \mathbb{R}^3_+$ such that $\tilde{z}^{\top}H(\tilde{u})A(\tilde{u})\tilde{z}< \sum\limits_{i=1}^3 \pi_i a_{i0} \tilde{u}_i^{-1} \tilde{z}_i^2$, that is
        \begin{align*}
            2\sum_{i=1}^3 \pi_i a_{ii} \tilde{z}_i^2 + \sum_{i,j=1,i\ne j}^3 \pi_i a_{ij} \tilde{u}_j \tilde{u}_i^{-1} \tilde{z}_i^2+ \sum_{i,j=1,i\ne j}^3 \pi_i a_{ij} \tilde{z}_i \tilde{z}_j <0 .
        \end{align*}
        This implies $\tilde{z} \neq 0$. Since \eqref{1.pd} holds, we scaling $\tilde{u}$ by $\lambda$ to obtain $\tilde{z}^{\top}H(\lambda\tilde{u})A(\lambda\tilde{u})\tilde{z} > 0$. Then
        \begin{align*}
            0< \tilde{z}^{\top}H(\lambda\tilde{u})A(\lambda\tilde{u})\tilde{z}
            &= \lambda^{-1} \sum_{i=1}^3 \pi_i a_{i0} \tilde{u}_i^{-1} \tilde{z}_i^2 + \left(2\sum_{i=1}^3 \pi_i a_{ii} \tilde{z}_i^2 + \sum_{i,j=1,i\ne j}^3 \pi_i a_{ij} \tilde{u}_j \tilde{u}_i^{-1} \tilde{z}_i^2+ \sum_{i,j=1,i\ne j}^3 \pi_i a_{ij} \tilde{z}_i \tilde{z}_j\right)\\
            &<0 \quad \text{if $\lambda$ is sufficient large}.
        \end{align*}
        This contradiction completes the proof. Conversely, (ii) $\Rightarrow$ (i) is obvious.
        
        (ii) $\Rightarrow$ (iii): It follows from Lemma \ref{lem.nec}. Conversely, (iii) $\Rightarrow$ (ii) follows from \eqref{2.eq2} after dropping the last three nonnegative terms on the right-hand side.
        
       When strict triangle condition holds, $z^{\top} H(u)A(u) z \ge \kappa \sum_{i=1}^3 z_i^2$ follows from Lemma \ref{lem.suf}.
    \end{proof}

    \section{Proof of Theorem 2}
    The second line on page 732 in \cite{CDJ2018} can be replaced by \eqref{2.inq2} with $z=\nabla u^k$, this yields an $L^2(Q_T)$ estimate for $\nabla u^k$. Hence Theorem \ref{thm.ex} follows form the same argument as in \cite[Theorem 1]{CDJ2018}.

\end{document}